\documentclass[11pt]{amsart}

\usepackage[T1]{fontenc}
\usepackage[utf8]{inputenc}
\usepackage[english]{babel}
\usepackage{amsmath,amssymb,amsthm}
\usepackage{enumitem}
\usepackage{tikz}
\usepackage{comment}
\usepackage{hyperref}

\renewcommand{\MR}[1]{}
\renewcommand{\Re}{\operatorname{Re}}
\newcommand{\Mult}{\operatorname{Mult}}

\newcommand{\D}{\mathbb{D}}

\newtheorem{theorem}{Theorem}[section]
\newtheorem{lemma}[theorem]{Lemma}
\newtheorem{proposition}[theorem]{Proposition}
\newtheorem{corollary}[theorem]{Corollary}

\theoremstyle{definition}

\newtheorem{remark}[theorem]{Remark}

\newtheorem*{remark*}{Remark}

\title{Optimal multiplier approximants}
\author{Alberto Dayan}
\thanks{A.D. was partially supported by the Emmy Noether Program of the German Research Foundation (DFG Grant 466012782) and by the grants PID2024-160326NA-I00, PID2024-160185NB-I00 and PID2025-167726NB-I00 from the Spanish Ministry of Science and Innovation.}
\address{Departament de Matemàtiques, Universitat Autònoma de Barcelona, 08193 Bellaterra (Barcelona), Spain}
\email{alberto.dayan@uab.cat}
\author{Michael Hartz}
\thanks{M.H. was partially supported by the Emmy Noether Program of the German Research Foundation (DFG Grant 466012782)}
\address{Fachrichtung Mathematik, Universit\"at des Saarlandes, 66123 Saarbr\"ucken, Germany}
\email{hartz@math.uni-sb.de}

\begin{document}

\begin{abstract}
We introduce the notion of optimal multiplier approximants (OMAs) associated to a function $f$ in a reproducing kernel Hilbert space. These are multipliers $\varphi$ minimizing $\|\varphi f - 1 \|$ subject to a multiplier norm bound. Like optimal polynomial approximants, optimal multiplier approximants detect cyclicity. We study in which classical spaces of analytic functions on the disc OMAs can have zeros. Moreover, we determine the rate of decay of the minimum when $f$ is a polynomial.
\end{abstract}

\maketitle

\section{Introduction}

Let $\mathcal{H}$ be a reproducing kernel Hilbert space of analytic functions on the open unit disc $\mathbb{D}$ 
and let $\Mult(\mathcal{H})$ be its multiplier algebra. A function $f \in \mathcal{H}$ is said to be \emph{cyclic} if $\Mult(\mathcal{H}) f$ is dense in $\mathcal{H}$. The study of cyclic functions in various function spaces is a vast subject with a rich history; see e.g.\ the textbooks
\cite{EKM+14,HedenmalmKorenblumZhu2000}.

In many concrete spaces of interest, a function $f \in \mathcal{H}$ is cyclic if and only if the smallest closed subspace of $\mathcal{H}$ that is invariant under multiplication by $z$ and that contains $f$ is the whole $\mathcal H$. Whenever polynomials are dense in $\mathcal H$, this suggests studying the minimization problem
\begin{equation}
  \label{eqn:OPA_infimum}
  \inf \{ \|p f - 1\|: \text{ $p$ is a polynomial of degree at most $n$}\}
\end{equation}
 and letting $n\to\infty$. Under mild assumptions on $\mathcal{H}$, for all $f\ne0$ there is a unique polynomial $p$ that achieves
the infimum; this is called the $n$-th optimal polynomial approximant (OPA).
The modern study of OPAs was initiated in a paper by Bénéteau, Condori, Liaw, Seco and Sola \cite{BCL+15}.
The subject has since attracted considerable attention, and many interesting properties of OPAs were found, see for instance \cite{BC21,BCS25,BMS21}. Two particular strands that have been investigated in detail are:
\begin{description}
\item[(a)]  What is the rate of decay
of the infimum in \eqref{eqn:OPA_infimum}
for concrete functions $f$? This can be regarded as a quantitative version of cyclicity;
\item[(b)] When can OPAs have zeros in $\mathbb{D}$ (and several-variable analogues)?
\end{description}
The minimization problem \eqref{eqn:OPA_infimum} and the study of the associated minimizers are very natural.
Nonetheless, when faced with the task of showing cyclicity of a given function $f \in \mathcal{H}$,
one typically does not construct polynomials $(p_n)$ for which $\|p_n f - 1\| \to 0$. Rather,
one often considers more general multipliers. For instance, a very common technique for showing cyclicity
of a non-vanishing function $f$ is to let $f_r(z) = f(r z)$ and to consider $\frac{f}{f_r}$.
The function $\frac{1}{f_r}$ is holomorphic in a neighborhood of $\overline{\mathbb{D}}$,
so under mild assumptions on $\mathcal{H}$, it will be a multiplier of $\mathcal{H}$. Thus if one can show
that $\| \frac{f}{f_r} - 1 \| \to 0$ as $r \to 1$, then $f$ will be cyclic. In fact, it even suffices
to show that the family $\frac{f}{f_r}$ remains bounded in $\mathcal{H}$, as this will imply weak convergence
of $\frac{f}{f_r}$ to $1$.

Motivated by this observation, we introduce a different minimization problem. Namely, for  $c > 0$, we consider
\begin{equation}
  \label{eqn:OMA_infimum}
d_f(c):=  \inf \{ \| \varphi f - 1 \|: \varphi \in \Mult(\mathcal{H}) \text{ and } \| \varphi\|_{\Mult(\mathcal{H})} \le c \}.
\end{equation}
A minimizer is called an \emph{optimal multiplier approximant (OMA)}, more precisely
a $c$-OMA associated to $f$.
We will show that under mild assumptions, minimizers exist and are unique.

The goal of this article is to initiate the study of OMAs in parallel to that of OPAs. In particular, we will study the following questions: 
\begin{description}
\item[(a)]  What is the
rate of decay of the infimum in \eqref{eqn:OMA_infimum} as $c \to \infty$ for concrete functions $f$?
\item[(b)] When can OMAs have zeros in $\mathbb{D}$?
\end{description}

 In most of what follows, $\mathcal H=\mathcal{H}_\gamma$ will be the reproducing kernel Hilbert space on the unit disc with kernel
\[
k(z, w):=\begin{cases}
\frac{1}{(1 - z \overline{w})^\gamma}\qquad&\gamma>0\\
 \frac{1}{z \overline{w}} \log\Big( \frac{1}{1 - z\overline{w}} \Big)\qquad&\gamma=0
\end{cases}.
\]
For $\gamma\in[0, 1)$, we recover, with equivalence of norms, a weighted Dirichlet space  
\[
\mathcal D_\gamma:=\left\{f\in \operatorname{Hol}(\D)\,\colon\,\int_\D|f'(z)|^2(1-|z|^2)^\gamma\,dA(z)<\infty\right\}
\]
The case $\gamma=1$ corresponds, with equal norms, to the Hardy space
\[
H^2=\left\{ f\in \operatorname{Hol}(\D)\,\colon\,\sup_{0\le r<1}\int_\mathbb{T}|f(r\xi)|^2\,dm(\xi)<\infty\right\},
\]
where $dm$ is the normalized Lebesgue measure on the unit circle $\mathbb T$. Finally, if $\gamma:=\alpha+2>1$ we get, again with equal norms, a Bergman type space on the unit disc
\[
A^2_\alpha
:=\left\{f\in \operatorname{Hol}(\D)\,\colon\, \int_\D|f(z)|^ 2dA_\alpha(z)<\infty\right\}
\]
where $dA_\alpha(z):=(\alpha+1)(1-|z|^2)^{\alpha} dA(z)$, and $dA(z)$ is the normalized area measure in the unit disc. Throughout this note, these spaces are equipped with the
Hilbert space norms induced by the reproducing kernels
above.

Our first main result describes the rate of decay of $d_f(c)$ to $0$ for a  polynomial $f$ without zeros in $\mathbb D$ in any of the aforementioned spaces:
\begin{theorem}
\label{theo:RateOfDecay}
Let $\gamma \ge 0$.
Let $f$ be a polynomial without zeros in $\mathbb D$ and let $m=m(f)>0$ be the highest multiplicity of a zero of $f$ on $\mathbb T$. In $\mathcal H_\gamma$, we have, as $c \to \infty$,
\[
d_f(c)\approx\begin{cases}
 c^{-\frac{\gamma}{2m}},\qquad&\gamma>0\\
        \frac{1}{\sqrt{\log(c)}},\qquad&\gamma=0
\end{cases}
\]
\end{theorem}
Here and in the sequel, we write $A\lesssim B$ if $A\le CB$ for some constant
$C>0$ independent of the relevant variables, and
$A\approx B$ if both $A\lesssim B$ and $B\lesssim A$.
The implicit constants may depend on the space and
on the function under consideration.

Theorem \ref{theo:RateOfDecay} shows that the rate of decay of $d_f(c)$ depends on
the order of vanishing $m$ whenever $\gamma>0$, whereas
the rate of decay of the OPA-infimum
\eqref{eqn:OPA_infimum} does not; see \cite{ST21}.

Our second main result deals with zeros of OMAs:
\begin{theorem}
    \label{theo:zeros}
 \begin{description}
     \item[(i)] 
Let $\varphi$ be an OMA associated to a function $f \in \mathcal{H_\gamma}$ with $f(0) \neq 0$:
 \begin{description}
     \item[(a)] If $0\le\gamma\le1$, then $\varphi$ is outer; 
     \item[(b)] If $1<\gamma\le 3$, then $\varphi$ does not vanish in $\D$.
     \end{description}
     \item[(ii)] For all $\gamma>3$ and $0<t<1$, there exist $0<r<1$ and $c>0$ such that
     \[
     \varphi(z)=c\,\frac{r-z}{1-rz}
     \]
     is the $c$-OMA in $\mathcal H_\gamma$ associated to
     \[
     f(z)=1+tz.
     \]
     In particular, $f$ and $1/f$ belong to $\mathcal H_\gamma$ but the $c$-OMA associated to $f$ vanishes in $\D$.
 \end{description}
\end{theorem}
In fact, $H^2$-OMAs can be described more explicitly; see Proposition \ref{prop:omaH^2}. Notice that Theorem \ref{theo:zeros} says that nontrivial $A^2_\alpha$-OMAs are always nonvanishing if and only if $-1<\alpha\le1$. On the other hand, degree-one $A^2_\alpha$- OPAs can vanish in $\D$ for all $\alpha>-1$, see \cite{BLSS19}.

We remark that the rates of decay in
Theorem \ref{theo:RateOfDecay} are invariant under
passage to equivalent Hilbert space norms.
Indeed, equivalent Hilbert space norms induce
equivalent multiplier norms, so the corresponding
functions $d_f$ are comparable up to a rescaling
of their arguments. On the other hand, switching to an equivalent norm can affect zeros of OMAs; see Remark \ref{rem:equiv_oma_zero}.

\medskip

This note is organized as follows. Section \ref{sec:generalprop} proves that, under some mild assumptions on $\mathcal H$, OMAs exist and are unique, and characterizes cyclicity of a function $f\in\mathcal H$ in terms of the values that the OMAs associated to $f$ attain at a point, see Lemma \ref{lem:OMA_cyclic_char}. This is reminiscent of analogous properties of OPAs. Section \ref{sec:rate} and Section \ref{sec:zeros} prove Theorem \ref{theo:RateOfDecay} and Theorem \ref{theo:zeros}, respectively.

\medskip

\textbf{Usage of AI:} ChatGPT and Claude were used for literature search, proofreading, writing code for preliminary numerical experiments and for some basic typesetting tasks. All mathematical arguments in the paper were developed and written by the authors, with one exception: Lemma \ref{lemma:Herglotz} and its application to the proof of Theorem \ref{theo:zeros}(ii) were found by ChatGPT, after the idea to use the variational characterization of OMAs in Lemma \ref{lem:basic_variational} was supplied.

\section{General properties of OMAs}
\label{sec:generalprop}
Even though the main focus of this article lies on spaces of analytic functions on the disc,
we develop the general theory of optimal multiplier approximants in greater generality since this does
not require any additional work. Throughout this section, let $\mathcal{H}$ be a reproducing kernel Hilbert space of functions on a set $\Omega$.
Let
\begin{equation*}
  \Mult(\mathcal{H}) = \{ \varphi: \Omega \to \mathbb{C} : \varphi f \in \mathcal{H} \text{ for all } f \in \mathcal{H} \}
\end{equation*}
be its multiplier algebra, equipped with the multiplier norm
\begin{equation*}
  \|\varphi\|_{\Mult(\mathcal{H})} = \sup \{ \|\varphi f\|_{\mathcal{H}} : f \in \mathcal{H}, \|f\|_{\mathcal{H}} \le 1 \}.
\end{equation*}

We will impose the following assumptions on $\mathcal{H}$:
\begin{enumerate}[label=\normalfont{(A\arabic*)}, ref=A\arabic*]
  \item \label{A1} the reproducing kernel $k$ is normalized at $x_0 \in \Omega$, meaning that $k(x,x_0) = 1$ for all $x \in \Omega$,
  \item \label{A2} $\Mult(\mathcal{H})$ is dense in $\mathcal{H}$, and
  \item \label{A3} whenever $\varphi \in \Mult(\mathcal{H}), f \in \mathcal{H}, \varphi f = 0$, then $\varphi = 0$ or $f = 0$.
\end{enumerate}
Note that (\ref{A3}) is automatically satisfied if $\mathcal{H}$ is a space of analytic functions on $\mathbb{D}$.

Given $f \in \mathcal{H} \setminus \{0\}$ and $c > 0$, consider the extremal problem
\begin{equation*}
  \inf \{ \| \varphi f - 1 \|: \varphi \in \Mult(\mathcal{H}) \text{ and } \| \varphi\|_{\Mult(\mathcal{H})} \le c \}.
\end{equation*}
We call a minimizer the \emph{(c-) optimal multiplier approximant (OMA)} (associated to $f$).

\begin{lemma}
  Under the above assumptions, optimal multiplier approximants exist and are unique.
\end{lemma}

\begin{proof}
  Existence:
  By identifying a multiplier with its multiplication operator, we may identify $\Mult(\mathcal{H})$ with a WOT (hence weak-$*$) closed
subalgebra of $B(\mathcal{H})$. In particular, $\Mult(\mathcal{H})$ carries a weak-$*$ topology in this way.
Given $f \in \mathcal{H}$, the map
  \begin{equation*}
    L: \Mult(\mathcal{H}) \to \mathbb{R}, \quad \varphi \mapsto \|\varphi f - 1 \|
  \end{equation*}
  is weak-$*$ lower semicontinuous, since $\varphi \mapsto \varphi f$ is weak-$*$--weak continuous and the norm
  is weakly lower semicontinuous.
  Hence $L$ attains its minimum on the weak-$*$ compact set of multipliers of multiplier norm at most $c$.

  Uniqueness: Let $\varphi,\psi$ be two $c$-OMAs associated to $f$ and let $a$ denote the value of the OMA infimum.
  Then
  \begin{align*}
    a \le \Big\| \frac{\varphi+\psi}{2} f - 1  \Big\| \le \frac{1}{2} \| \varphi f - 1 \| + \frac{1}{2} \|\psi f - 1 \| = a.
  \end{align*}
  So we have equality in the triangle inequality,
  hence by strict convexity of the norm in $\mathcal{H}$, it follows that
  $\varphi f = \psi f$. Assumption (\ref{A3}) implies that $\varphi = \psi$.
\end{proof}

Note that if $f(x_0) = 0$, then $\|\varphi f - 1 \| \ge 1$ for all $\varphi \in \Mult(\mathcal{H})$, so $\varphi = 0$
is the unique $c$-OMA for every $c \ge 0$.
To exclude this trivial case, we will often assume that $f(x_0) \neq 0$.

The following two lemmas give some restrictions on multipliers that can be OMAs.

\begin{lemma}
  \label{lem:basic_variational}
  A non-zero multiplier $\varphi$ is an OMA associated to $f$ if and only if
  \begin{equation}
  \label{eqn:variational}
    \Re \langle f \varphi - 1, f(\psi - \varphi) \rangle  \ge 0
  \end{equation}
   for all $\psi \in \Mult(\mathcal{H})$ with $\|\psi\|_{\Mult(\mathcal H)} \le \|\varphi\|_{\Mult(\mathcal H)}$.
\end{lemma}

\begin{proof}
  If \eqref{eqn:variational} holds, then if $\|\psi\|_{\Mult(\mathcal H)}\le\|\varphi\|_{\Mult(\mathcal H)}$
  \[
  \begin{split}
\|1-\psi f\|^2=&\|1-\varphi f+(\varphi-\psi)f\|^2\\
=&\|1-\varphi f\|^2+\|(\varphi-\psi)f\|^2+2\Re\langle1-\varphi f, (\varphi-\psi) f\rangle\\
\ge&\|1-\varphi f\|^2,
  \end{split}
  \]
  so $\varphi$ is the $\|\varphi\|_{\Mult(\mathcal{H})}$-OMA associated to $f$.

  For the other implication, for all $t \in [0,1]$ the function $\varphi + t (\psi - \varphi)$ is admissible for the OMA infimum, so we have
  \begin{align*}
    \|f \varphi - 1\|^2 &\le \|f (\varphi + t (\psi - \varphi)) - 1\|^2 \\
                        &= \|f \varphi - 1 \|^2 + 2 t \Re \langle f \varphi -1 , f(\psi - \varphi) \rangle +t^2 \|f(\psi - \varphi)\|^2.
  \end{align*}
  The derivative at $t=0$ is non-negative, which gives \eqref{eqn:variational}.
\end{proof}

\begin{lemma}
  \label{lem:OMA_at_x0}
 If $\varphi$ is an OMA associated to $f$, then
\[
0\le f(x_0)\varphi(x_0)\le 1
\quad\text{and}\quad
\|\varphi f\|^2\le\varphi(x_0)f(x_0).
\]
Moreover, if $f(x_0) \neq 0$, then
$f(x_0)\varphi(x_0)>0$.
\end{lemma}

\begin{proof}
  To establish the first two inequalities, we may assume that $\varphi \neq 0$.
  Note that
  \begin{equation*}
    \|\varphi f - 1\|^2 = \|\varphi f\|^2 - 2 \Re \varphi(x_0) f(x_0) + 1.
  \end{equation*}
  Since $\varphi$ is an OMA, we must have $\varphi(x_0) f(x_0) \ge 0$;
  otherwise, we could decrease $\|\varphi f - 1 \|$ by multiplying $\varphi$ by a unimodular constant.
  Next, we use Lemma \ref{lem:basic_variational} with $\psi = 0$ to find that
  \begin{equation*}
    \|f \varphi\|^2 \le \Re f(x_0) \varphi(x_0).
  \end{equation*}
  Moreover, the left-hand side is at least $|\varphi(x_0) f(x_0)|^2$, which gives $f(x_0) \varphi(x_0) \le 1$.

  Let $f(x_0) \neq 0$. We claim that $\varphi \neq 0$. Indeed, taking a constant multiplier $\lambda$
  for sufficiently small $|\lambda|$, we have
  \[
    \|\lambda f - 1 \|^2 = |\lambda|^2 \|f\|^2 - 2 \Re \lambda f(x_0) + 1,
  \]
  which can be made strictly less than $1$. Hence $\varphi \neq 0$ and so assumption (\ref{A3}) implies that $f(x_0) \varphi(x_0) > 0$.
\end{proof}

As for OPAs, the values of OMAs at $x_0$ can be used to characterize cyclicity of functions.
\begin{lemma}
\label{lem:OMA_cyclic_char}
  Let $\varphi_c$ be the $c$-OMA associated to $f$. The following are equivalent:
  \begin{enumerate}[label=\normalfont{(\roman*)}]
    \item $f$ is cyclic;
    \item $ \|\varphi_c f - 1\| \to 0$ as $c \to \infty$;
    \item $\varphi_c(x_0) f(x_0) \to 1$ as $c \to \infty$.
  \end{enumerate}
\end{lemma}

\begin{proof}
  (i) $\Rightarrow$ (ii) $\Rightarrow$ (iii) is trivial and (ii) $\Rightarrow$ (i) follows from density of $\Mult(\mathcal{H})$ in $\mathcal{H}$.

  (iii) $\Rightarrow$ (ii): By Lemma \ref{lem:OMA_at_x0}, we have
  \begin{equation*}
    \|\varphi_c f - 1\|^2 = \|\varphi_c f\|^2 - 2 \Re \varphi_c(x_0) f(x_0) + 1
    \le 1 - \varphi_c(x_0) f(x_0). \qedhere
  \end{equation*}
\end{proof}

\section{Rate of decay}
\label{sec:rate}
The goal of this section is to determine the rate of decay of
\[
    d_f(c) = \inf \{ \|\varphi f - 1 \|_{\mathcal{H_\gamma}}: \varphi \in \Mult(\mathcal H_\gamma) \text{ and } \|\varphi\|_{\Mult(\mathcal H_\gamma)} \le c \}
\]
for polynomials $f$ in $\mathcal H_\gamma$ and $\gamma\ge0$. 
Since point evaluations are continuous, a polynomial $f\in\mathbb{C}[z]$ needs to be non-vanishing in $\D$ in order for it to be cyclic. On the other hand, if $f$ does not vanish on the closed unit disc, then $1/f$ is a multiplier of all the spaces mentioned above, hence $d_f(c)$ is $0$ for all $c$ sufficiently large. Therefore, the interesting case is when $f$ has no zeros in the open disc and at least one zero on the unit circle.
It is well known that any such polynomial is cyclic in $\mathcal{H}_\gamma$ for all $\gamma\ge0$; our quantitative estimates below will also imply  $d_f(c)\to 0$ as $c \to \infty$, and hence once again show cyclicity of $f$ by  Lemma \ref{lem:OMA_cyclic_char}.

Let $m(f)$ be the highest multiplicity of a root of $f$ on $\mathbb T$. By rotation invariance of the spaces $\mathcal H_\gamma$, we may assume that a zero of highest multiplicity is at $z=1$.

An upper bound for the rate of decay of the OPA minimum \eqref{eqn:OPA_infimum} when $f$ is a polynomial was studied in \cite[Prop. 3.2]{BCL+15}. It was later proved in \cite{ST21} that the rate of decay does not depend on the degree of $f$. On the other hand, we will see that the rate of decay of $d_f(c)$  picks up a dependence on $m(f)$ whenever $\gamma>0$.

First, we observe that bounded point evaluations and the boundedness of multipliers give a lower bound on $d_f(c)$.
\begin{proposition}
  \label{prop:lower_bound}
  Let $f \in \mathbb{C}[z]$ be a polynomial without zeros in $\mathbb{D}$ that
  has at least one zero on $\mathbb{T}$ and let $m = m(f)$.
  If $\gamma > 0$, then
    \begin{equation*}
      d_f(c) \gtrsim
        c^{- \frac{\gamma}{2 m}}.
    \end{equation*}
    as $c \to \infty$.
  If $\gamma = 0$, then
  \begin{equation*}
d_f(c)   \gtrsim \frac{1}{\sqrt{\log(c)}}
  \end{equation*}
  as $c\to\infty$.
\end{proposition}

\begin{proof}
  Let $f(z) = (1 - z)^m q(z)$, where $q$ is a polynomial without zeros in $\mathbb{D}$, and fix a multiplier $\varphi$ of norm $\|\varphi\|_{\Mult(\mathcal{H}_\gamma)} \le c$. Note that  $|f(r)| \le \kappa (1 - r)^m$ for some $\kappa > 0$ and the bound on point evaluation in $\mathcal{H}_\gamma$ yields, for all $r \in (0,1)$,
  \begin{align*}
    \|\varphi f - 1\|\ge & \frac{1}{k(r,r)^{1/2}} |\varphi(r) f(r)  -1| \\
    &\ge \frac{1}{k(r,r)^{1/2}} (1 - c \kappa (1 - r)^m).
  \end{align*}
Choose $r = 1 - (2 c \kappa)^{- \frac{1}{m}}$, which makes the last factor equal to $\frac{1}{2}$. Then
  \begin{equation*}
    \|\varphi f - 1\| \ge \frac{1}{2 k(r,r)^{1/2}} \approx \begin{cases}
        c^{-\frac{\gamma}{2m}}&\quad\gamma>0\\
        \frac{1}{\sqrt{\log(c)}}&\quad\gamma=0.
    \end{cases} \qedhere
  \end{equation*}
  
\end{proof}

In order to prove Theorem \ref{theo:RateOfDecay}, it remains to deduce a matching upper bound. The following lemma gives a reduction to the case when $f$ is a polynomial with a single (multiple) root.

\begin{lemma}
  \label{lem:single_root}
  Let $f(z) = (\lambda_1 - z)^{m_1} \cdot \ldots \cdot (\lambda_r - z)^{m_r}$, for some $\lambda_1,\dots,\lambda_r$ pairwise distinct and positive integers $m_1, \dots, m_r$.
  Then there exists a constant $\kappa > 0$, depending on $f$, such that for all $c > 0$,
  we have
  \begin{equation*}
    d_f(\kappa c) \lesssim \max_j d_{ (\lambda_j - z)^{m_j}}(c).
  \end{equation*}
\end{lemma}

\begin{proof}
  We use the partial fraction decomposition
  \begin{equation*}
    \frac{1}{f(z)} = \sum_{j=1}^r \frac{c_j(z)}{(\lambda_j - z)^{m_j}},
  \end{equation*}
  where each $c_j$ is a polynomial.
  Define
  \begin{equation*}
    q_j(z) = c_j(z) \prod_{i \neq j} (\lambda_i - z)^{m_i}.
  \end{equation*}
  Then
  \begin{equation}
    \label{eqn:parfrac_1}
    c_j(z) f(z) = (\lambda_j - z)^{m_j} q_j(z)
    \quad \text{ and } \quad
    \sum_{j=1}^r q_j(z) = 1.
  \end{equation}
  Given $c > 0$, let $\varphi_j \in \Mult(\mathcal{H}_\gamma)$ with $\|\varphi_j\|_{\Mult(\mathcal{H}_\gamma)} \le c$ be multipliers so that
  \[
    \|\varphi_j (\lambda_j - z)^{m_j} -1 \| = d_{ (\lambda_j - z)^{m_j}}(c).
  \]
  Define
  \[
    \varphi = \sum_{j=1}^r c_j(z) \varphi_j(z).
  \]
  Then $\|\varphi\|_{\Mult(\mathcal{H}_\gamma)} \le \kappa c$,
  where $\kappa = \sum_{j=1}^r \|c_j\|_{\Mult(\mathcal{H}_\gamma)}$.
  From \eqref{eqn:parfrac_1}, we have
  \begin{equation*}
    \varphi f - 1 = \sum_{j=1}^r q_j( (\lambda_j - z)^{m_j} \varphi_j - 1),
  \end{equation*}
  so
  \begin{equation*}
    d_f( \kappa c) \le \sum_{j=1}^r \|q_j\|_{\Mult(\mathcal{H}_\gamma)} \| (\lambda_j - z)^{m_j} \varphi_j - 1\| \lesssim \max_j d_{ (\lambda_j - z)^{m_j}}(c). \qedhere
  \end{equation*}
\end{proof}

If $|\lambda| > 1$, then $\frac{1}{\lambda - z}$ is holomorphic in a neighborhood of $\overline{\mathbb D}$ and hence a multiplier of $\mathcal H_\gamma$. Therefore, $d_{(\lambda - z)^m}(c) = 0$ for sufficiently large $c$. By rotation invariance and the obvious scaling behavior of $d_f$, it therefore remains to consider the polynomial $(1 - z)^{m}$:
\begin{proposition}
\label{prop:onezero}
    Let $f(z)=(1-z)^m$, $m\ge1$. If $\gamma>0$, then
    \[
d_f(c)\lesssim c^{-\frac{\gamma}{2m}}
    \]
    as $c \to \infty$.
    If $\gamma=0$, then
    \[
d_f(c)\lesssim\frac{1}{\sqrt{\log(c)}}
    \]
    as $c\to\infty$.
\end{proposition}

Before proving this result in general, we will give a simpler proof which only
works in the range $\gamma \in (0,2)$. This proof uses the idea, mentioned in the introduction,
that one can prove cyclicity of $f$ by considering $\frac{f}{f_r}$.
We require the following multiplier bound:

\begin{lemma}
  \label{lem:mult_bound}
  Let $\gamma > 0$ and $0 \le r < 1$. Then
  \begin{equation*}
    \Big \| \frac{1}{1 - r z} \Big\|_{\Mult(\mathcal{H}_\gamma)} \approx \frac{1}{1-r}.
  \end{equation*}
\end{lemma}

\begin{proof}
  Let $\varphi(z) = \frac{1}{1-rz}$.
  It is clear that $\|\varphi\|_\infty = \frac{1}{1-r}$. If $\gamma \ge 1$, then
  the multiplier norm equals the supremum norm, and we are done. For $0 < \gamma \le 1$,
 \cite[Theorem 14.8]{AHM+22} shows that
 \begin{equation*}
   \|\varphi\|_\infty \le \|\varphi\|_{\Mult(\mathcal{H}_\gamma)} \lesssim \max( \|\varphi\|_\infty, \|\varphi\|_{\mathcal H_0}).
 \end{equation*}
  Moreover,
  \begin{equation*}
    \|\varphi\|_{\mathcal H_0}^2= \sum_{n=0}^\infty (n+1) r^{2 n} \approx \frac{1}{(1 - r)^2},
  \end{equation*}
  which gives the result.
\end{proof}

\begin{proof}[Proof of Proposition \ref{prop:onezero}, $0 < \gamma < 2$]
In order to estimate $d_{(1 - z)^m}(c)$, we will use the multiplier $\varphi(z) = \frac{1}{(1 - rz )^m}$. Let $g(z) = \frac{1 - z}{1 - r z}$.
Then
\begin{equation*}
  \Big(\frac{1 - z}{1 - r z}\Big)^m - 1 = (g-1) \sum_{j=0}^{m-1} g^j.
\end{equation*}
Moreover,
\begin{equation*}
  \|g\|_{\Mult(\mathcal{H}_\gamma)}
  = \left\| 1 +  (r-1) \frac{z}{1 - r z} \right\|_{\Mult(\mathcal{H}_\gamma)}
  \le 1 + (1 - r) \Big\| \frac{z}{1 - r z} \Big\|_{\Mult(\mathcal{H}_\gamma)} \lesssim 1
\end{equation*}
by Lemma \ref{lem:mult_bound}. Hence
\begin{align*}
  \Big\| \Big(\frac{1 - z}{1 - r z}\Big)^m - 1 \Big\|^2_{\mathcal{H}_\gamma} \lesssim
  \Big\| \frac{1 - z}{1 - r z} - 1 \Big\|^2_{\mathcal{H}_\gamma}
  &= (1 - r)^2 \Big\| \frac{z}{1 - r z} \Big\|^2_{\mathcal{H}_\gamma} \\
  &\lesssim (1 - r)^2 \sum_{n=0}^\infty (n+1)^{1 - \gamma } r^{2 n} \\
  &\approx (1 - r)^{\gamma},
\end{align*}
where we used the fact that $\gamma < 2$.

Moreover, again by Lemma \ref{lem:mult_bound}, we have
\begin{equation*}
  \Big\| \frac{1}{(1 - r z)^m} \Big\|_{\Mult(\mathcal{H}_\gamma)} \lesssim \Big\| \frac{1}{1 - r z} \Big\|^m_{\Mult(\mathcal{H}_\gamma)} \approx \frac{1}{(1-r)^m}.
\end{equation*}
This shows that
\begin{equation*}
  d_{(1-z)^m}(c) \lesssim  c^{- \frac{\gamma}{2 m}}. \qedhere
\end{equation*}
\end{proof}

Note that this argument does not give the correct rate of decay for $\gamma \ge 2$, 
and it does not give an upper bound converging to zero for $\gamma = 0$.
The following argument covers all $\gamma \ge 0$.

\begin{proof}[Proof of Proposition \ref{prop:onezero}, $\gamma\ge0$]
    Set $D_k(z):=1+z+\dots+z^k$ and let $\lambda_0, \dots, \lambda_n \ge 0$ so that $\sum_k\lambda_k=1$ to be chosen later. Define 
    \begin{equation}
    \label{eqn:mult_m}
    \varphi:=\sum_{k=0}^n\lambda_k D_k^m.
    \end{equation}
Since
\[
    \|D_k\|_\infty=1+k,\qquad \|D_k\|_{\mathcal{H}_0}\approx 1+k
    \]
we have that 
\begin{equation}
\label{eqn:mult>0}\|D_k\|_{\Mult(\mathcal{H_\gamma})}\lesssim 1+k\qquad \gamma>0
\end{equation}
see \cite[Theorem 14.8]{AHM+22}. Moreover, in the Dirichlet case the multiplier norm of $D_k$ is controlled via
\begin{equation}
\label{eqn:mult_0}
\|D_k\|_{\Mult(\mathcal{H}_0)}\lesssim\max\left\{\|D_k\|_\infty, \left(\sum_{j=0}^k(1+j)\log(2+j)\right)^\frac{1}{2}\right\}\approx (1+k)\sqrt{\log(2+k)},
\end{equation}
see \cite[Prop. 18]{BS84}.
Combining \eqref{eqn:mult_m}, \eqref{eqn:mult>0} and \eqref{eqn:mult_0} we obtain
\begin{equation}
\label{eqn:multnorm}
\|\varphi\|_{\Mult(\mathcal{H}_\gamma)}\lesssim\begin{cases}
    (1+n)^m&\quad\gamma>0\\
    \left((1+n)\sqrt{\log(2+n)}\right)^m&\quad\gamma=0.
\end{cases}
\end{equation}

On the other hand, $(1-z)D_k(z)=1-z^{k+1}$. Hence a computation shows that for any $\gamma\ge0$
\begin{align*}
  \left\|1-(1-z)^m\varphi(z)\right\|_{\mathcal H_\gamma}^2&=\left\|\sum_{k=0}^n\lambda_k\left(\left(1-z^{k+1}\right)^m-1\right)\right\|^2_{\mathcal H_\gamma} \\ &\lesssim\sum_{j=1}^m\binom{m}{j}\left\|\sum_{k=0}^n\lambda_kz^{j(k+1)}\right\|^2_{\mathcal H_\gamma} \\
  &\approx\sum_{k=0}^n\lambda_k^2(1+k)^{1-\gamma},
\end{align*}
where we used that $\|z^N\|^2_\gamma\approx(1+N)^{1-\gamma}$ for $N\ge0$.
Let $\Lambda_n:=\sum_{k=0}^n(1+k)^{\gamma-1}$, and set
\[
\lambda_k:=\frac{(1+k)^{\gamma-1}}{\Lambda_n}.
\]
Then
\[
\left\|1-(1-z)^m\varphi(z)\right\|_{\mathcal H_\gamma} \lesssim \frac{1}{\sqrt{\Lambda_n}}.
\]
The claim follows from \eqref{eqn:multnorm} and the fact that
\[
\Lambda_n\approx\begin{cases}
    (1+n)^\gamma&\quad\gamma>0\\
    \log(2+n)&\quad\gamma=0
\end{cases}
\]
by choosing $n$ of order $c^{1/m}$ when $\gamma > 0$ and of order $c^{1/(2m)}$ when $\gamma = 0$.
\end{proof}

The upper bound in Theorem \ref{theo:RateOfDecay} now follows by combining Lemma \ref{lem:single_root} and Proposition \ref{prop:onezero}; the lower bound was established in Proposition \ref{prop:lower_bound}.

\section{Zeros of OMAs}
\label{sec:zeros}
In this section, we study in which classical spaces on the disc OMAs of functions $f$ with $f(0) \neq 0$ can have zeros.
The problem of whether an OPA can vanish in the unit disc has motivated a lot of research on optimal polynomial approximants. It was proved in \cite{BKLSS16} that OPAs are always non-vanishing in the unit disc in Dirichlet-type spaces and on the Hardy space on the unit disc. On the other hand, OPAs can vanish in all weighted Bergman spaces. The smallest absolute value of a root of an OPA in $A^2_\alpha$ is, in fact, $\frac{2\sqrt{\alpha+2}}{\alpha+3}$, \cite{BLSS19}. Very recently, zeros of OPAs for spaces of analytic functions in several variables were also studied, see \cite{BCS25}.

We will show below that OMAs are outer in Dirichlet-type spaces and in the Hardy space (hence non-vanishing), and that all OMAs are non-vanishing in $A^2_\alpha$ if and only if $-1<\alpha\le1$. In particular, some weighted Bergman spaces have non-vanishing OMAs, in contrast with OPAs.

\subsection{Dirichlet-type spaces}
We make the standing assumption that $\mathcal{H}$ is a reproducing kernel Hilbert space of analytic functions on $\mathbb{D}$ whose
reproducing kernel is normalized at $0$. Recall that the backward shift of a holomorphic function $f$ on $\mathbb{D}$ is the holomorphic function
\begin{equation*}
  (L f)(z) = \frac{f(z) - f(0)}{z}.
\end{equation*}
We say that the backward shift is contractive on $\mathcal{H}$ if
\begin{equation*}
  f \in \mathcal{H} \Rightarrow L f \in \mathcal{H} \quad \text{ and } \quad \|L f\|_{\mathcal{H}} \le \|f\|_{\mathcal{H}} \quad \text{ for all } f \in \mathcal{H}.
\end{equation*}
Under our normalization hypothesis, this is equivalent to demanding that
\begin{equation*}
  f \in \mathcal{H}, f(0) = 0 \Rightarrow \frac{f}{z} \in \mathcal{H} \quad \text{ and }
  \Big\| \frac{f}{z} \Big\|_{\mathcal{H}} \le \|f\|_{\mathcal{H}} \quad \text{ for all } f \in \mathcal{H}.
\end{equation*}
Such spaces have been studied extensively, see for example \cite{AM19,FMR20}.
In particular, this class of spaces contains $H^2$, the Dirichlet space $\mathcal{D}$,
the spaces $\mathcal H_\gamma$ for $0 \le \gamma \le 1$,
all weighted $H^2$ spaces for which $\|z^n\|$ is nondecreasing,
superharmonically weighted Dirichlet spaces $\mathcal{D}(\mu)$ and de Branges--Rovnyak spaces; see \cite[Section 2.5]{AM19} for a more comprehensive list of examples.

\begin{proposition}
  \label{prop:OMA_outer}
  Let $\mathcal{H} \subseteq H^2$ and assume that the backward shift is contractive on $\mathcal{H}$.
  Let $f \in \mathcal{H}$ with $f(0) \neq 0$.
  Then every OMA associated to $f$ is an outer function.
\end{proposition}

\begin{proof}
  Let $\varphi$ be the $c$-OMA associated to $f$, which is not zero by Lemma \ref{lem:OMA_at_x0}. Then $\varphi \in H^\infty$, so $\varphi$ has an inner/outer factorization $\varphi = \theta \psi$.
  We will show that $\theta$ is constant.

  We claim that $\psi \in \Mult(\mathcal{H})$ with
  \begin{equation}
    \label{eqn:contractive_divisor_mult}
    \|\psi h \|_{\mathcal{H}} \le \|\varphi h\|_{\mathcal{H}} \quad \text{ for all } h \in \mathcal{H}.
  \end{equation}
  Indeed, a theorem of Fricain, Mashreghi and Rupam \cite[Theorem 3.6]{FMR20} shows that if $g \in \mathcal{H}$ and $\frac{g}{\theta} \in H^2$, then $\frac{g}{\theta} \in \mathcal{H}$ and $\|\frac{g}{\theta}\|_{\mathcal{H}} \le \|g\|_{\mathcal{H}}$.
  Thus, if $h \in \mathcal{H}$, then $\theta \psi h = \varphi h \in \mathcal{H}$ and since $\mathcal{H} \subset H^2$, we have $\psi h \in H^2$. Applying the result of Fricain, Mashreghi and Rupam to $g = \theta \psi h$ implies that $\psi h \in \mathcal{H}$
  and $\|\psi h\|_{\mathcal{H}} \le \|\varphi h\|_{\mathcal{H}}$, which proves the claim.

  By the last paragraph, $\|\psi\|_{\Mult(\mathcal{H})} \le c$, so $\psi$ is also admissible for the OMA infimum, and hence
  \begin{equation*}
   \|\varphi f - 1\|^2 \le \|\psi f - 1\|^2.
  \end{equation*}
  Expanding both sides gives
  \begin{equation*}
    \|\varphi f\|^2 - 2 \Re \varphi(0) f(0) \le \|\psi f\|^2 - 2 \Re \psi(0) f(0).
  \end{equation*}
  Using \eqref{eqn:contractive_divisor_mult}, we conclude that
  \begin{equation*}
    \Re \psi(0) f(0) \le \Re \varphi(0) f(0) = \Re \theta(0) \psi(0) f(0).
  \end{equation*}
  By absorbing unimodular factors into $\theta$ in the beginning, we may assume that $\psi(0) f(0) > 0$.
  Then the last inequality implies that $\theta(0) = 1$, hence $\theta$ is constant, as desired.
\end{proof}

\subsection{The Hardy space}
In the case of $H^2$, OMAs can be described more explicitly.

\begin{proposition}
\label{prop:omaH^2}
    Let $f \in H^2$ such that $f(0) \neq 0$ and let $\varphi$ be a $c$-OMA associated to $f$. Then there exists a constant $k \in (0,1]$ such that $\varphi$ is the outer function with $|\varphi| = \min(\frac{k}{|f|},c)$ almost everywhere on $\mathbb T$ and $\varphi(0) f(0) > 0$.
\end{proposition}

\begin{proof}
    We may assume without loss of generality that $f(0) > 0$.
    Proposition \ref{prop:OMA_outer} shows that $\varphi$ is outer. Thus,
    \[ 
        \|\varphi f - 1\|^2 = \int_{\mathbb T} |\varphi f|^2 \, dm - 2 f(0) \exp\Big(  \int_{\mathbb T} \log |\varphi| \, d m \Big) + 1.
    \]
    Let $\varepsilon > 0$ and let $A_\varepsilon = \{|\varphi| \le c - \varepsilon\}$. We will show with a variational argument that $|\varphi f|$ is constant almost everywhere on $A_\varepsilon$. Thus, let $h$ be a real-valued bounded measurable function on $\mathbb T$ supported in $A_\varepsilon$. Then for real $t$ close to zero, the outer function with boundary values of modulus $|\varphi|( 1 + t h)$ is admissible for the oma infimum, hence
    \begin{align*}
        0 &= \frac{d}{dt} \Big|_{t=0} \Big( \int_{\mathbb T} |\varphi f|^2( 1 + t h)^2 \, dm - 2 f(0) \exp\Big( \int_{\mathbb T} \log( |\varphi| (1  + t h)) \, dm\Big) \Big) \\
        &= 2 \int_{\mathbb T} h \Big( |\varphi f|^2 - \varphi(0) f(0) \Big) \, dm.
    \end{align*}
    It follows that $|\varphi f|^2 = \varphi(0) f(0)$ almost everywhere on $A_\varepsilon$, and hence almost everywhere on $\{ | \varphi| < c \}$. Since $\varphi(0) f(0) \in (0,1]$ by Lemma \ref{lem:OMA_at_x0}, we may define $k = (\varphi(0) f(0))^{1/2} \in (0,1]$, and we have $|\varphi| = \frac{k}{|f|}$ almost everywhere on $\{|\varphi| < c\}$.

    We finish the proof by showing that $|\varphi| \le \frac{k}{|f|}$ almost everywhere on $\mathbb T$, which then yields the result.
    To this end, let $h$ be a non-negative bounded measurable function on $\mathbb T$.
    Then for small $t \le 0$, the outer function with boundary values of modulus
    $|\varphi|(1 + t h)$ is admissible, hence
    \begin{align*}
        0 &\ge \frac{d}{dt} \Big|_{t=0} \Big( \int_{\mathbb T} |\varphi f|^2( 1 + t h)^2 \, dm - 2 f(0) \exp\Big( \int_{\mathbb T} \log( |\varphi| (1  + t h)) \, dm\Big) \Big) \\
        &= 2 \int_{\mathbb T} h \Big( |\varphi f|^2 - \varphi(0) f(0) \Big) \, dm.
    \end{align*}
    This implies that $|\varphi f|^2 - \varphi(0) f(0) \le 0$ almost everywhere,
    so since $k^2 = \varphi(0) f(0)$, the claim follows.
\end{proof}
Proposition \ref{prop:OMA_outer} and Proposition \ref{prop:omaH^2} establish Theorem \ref{theo:zeros} (i) (a).
\begin{remark}
  The proof of Lemma \ref{lem:OMA_cyclic_char} shows that $k = (\varphi(0) f(0))^{1/2} < 1$ unless $\varphi = \frac{1}{f}$.
\end{remark}

\subsection{Bergman-type spaces}

The non-vanishing of the OMAs can be proved also for those spaces that have contractive zero divisors. It was shown in \cite{Hedenmalm91} that the unweighted Bergman space $A^2:=A^2_0$ has the following property: given a zero set $0\notin Z\subset\D$ for $A^2$, there exists a  function $G_Z$ in $A^2$ (unique, up to multiplication by a unimodular constant) such that $\|G_Z\|_{A^2}\le1$, $G_Z$ vanishes exactly on $Z$ and 
\begin{equation}
\label{eqn:zerodivisor}
\left\|\frac{f}{G_Z}\right\|_{A^2}\le\|f\|_{A^2}
\end{equation}
for any function $f$ in the Bergman space which vanishes on $Z$. As in the proof of Proposition \ref{prop:OMA_outer}, as a consequence, the contractive divisor property of $G_Z$ extends to $H^\infty$, the multiplier algebra of $A^2$. Namely, 
\begin{equation}
\label{eqn:contractivedivisor_mult}
\left\|\frac{\varphi}{G_Z}\right\|_\infty\le\|\varphi\|_\infty
\end{equation}
for any $H^\infty$-function $\varphi$ that vanishes on $Z$. As for the weighted Bergman spaces $A^2_\alpha$, i.e., the reproducing kernel Hilbert space on $\D$ with kernel $\frac{1}{(1-\overline\lambda z)^{2+\alpha}}$, Hedenmalm's result extends for $-1<\alpha\le1$ (see \cite{Shimorin95} for the case $-1<\alpha<1$ and \cite{Hedenmalm92} for $\alpha=1$), while contractive zero divisors do not exist in general in $A^2_\alpha$ for $\alpha>1$, \cite{HedenmalmZhu1992}. 
\begin{lemma}
  \label{lem:Bergman_non-vanishing}
  Let $-1<\alpha\le1$ and let $f \in A^2_\alpha$ with $f(0) \neq 0$. Then no OMA associated to $f$  vanishes in $\D$.
\end{lemma}
\begin{proof}
 Suppose that $\varphi\in H^\infty$ is a $c$-OMA associated to $f\in A^2_\alpha$, and assume that $\varphi(\lambda)=0$ for some $\lambda\in\D$. Then $\lambda\ne0$ by Lemma \ref{lem:OMA_at_x0}. Let $G_\lambda$ be the contractive zero divisor in $A^2_\alpha$ for the set $\{\lambda\}$. Then $\psi:=\varphi/G_\lambda$ is also a multiplier of norm at most $c$ thanks to \eqref{eqn:contractivedivisor_mult}, and 
\[
\|1-\psi f\|^2_{A^2_\alpha}=1+\left\|\frac{\varphi f}{G_\lambda}\right\|^2_{A^2_\alpha}-2\frac{\varphi(0)f(0)}{G_\lambda(0)}<1+\|\varphi f\|^2_{A^2_\alpha}-2\varphi(0)f(0)=\|1-\varphi f\|^2_{A^2_\alpha},
\]
where the inequality uses \eqref{eqn:zerodivisor}, the fact that  $G_\lambda$ can be chosen so that $0<G_\lambda(0)<1$, and Lemma \ref{lem:OMA_at_x0}. This violates the minimality of $\varphi$ as an OMA associated to $f$, and produces the desired contradiction.
\end{proof}

This establishes Theorem \ref{theo:zeros} (i) (b).

The function $G_Z$ arises as the solution of the extremal problem
\begin{equation}
\label{eqn:extremal_problem}
\sup\left\{\Re(g(0))\,\colon\, \|g\|_{A^ 2_\alpha}\le1,\, g_{|Z}=0\right\}.
\end{equation}
This extremal problem has a solution for all $\alpha > -1$, which we continue to denote by $G_Z$.
Namely,
the supremum is achieved when $g$ is the normalized reproducing kernel at the origin of the closed subspace
\[
A^2_{\alpha, Z}:=\{g\in A^2_\alpha\,\colon\, g_{|Z}=0\}\subset A^ 2_\alpha.
\]
This defines $G_Z$ also in the range $\alpha > 1$, even though it need not be
a contractive zero divisor.
Clearly $G_Z$ vanishes at $Z$.
If $g_Z$ denotes the orthogonal projection of $1$ onto $(A^2_{\alpha, Z})^\perp$,
then
\[
G_Z=\frac{1-g_Z}{\|1-g_Z\|_{A^ 2_\alpha}}.
\]
In particular, if $Z$ is a finite set, then $g_Z$ is a finite linear combination of reproducing
kernels, and hence $G_Z \in H^\infty$.
\begin{lemma}
    \label{lemma:Blaschke_OMA}
    Let $0\notin Z\subset\D$ be a finite configuration of points in $\D$, and let $B_Z$ be its associated Blaschke product. Then, for all $\alpha>-1$, the $c$-OMA associated to $B_Z$ in $A^2_\alpha$ is 
    \[
    f_Z:=\frac{1-g_Z}{B_Z}
    \]
 for all $c\ge\|f_Z\|_\infty$.
 \end{lemma}
\begin{proof}
The idea of the proof is to use orthogonality. Since $1= B_Zf_Z+g_Z$, given any $\psi\in H^ \infty$ we obtain
\[
\|1-\psi B_Z\|^2_{A^2_\alpha}=\|g_Z+(f_Z-\psi)B_Z\|^ 2_{A^2_\alpha}=\|g_Z\|^2_{A^2_\alpha}+\|(f_Z-\psi)B_Z\|^ 2_{A^2_\alpha}
\]
since $B_Z H^\infty\subset A^2_{\alpha, Z}$. Thus $\|1-\psi B_Z\|_{A^2_\alpha}$ is minimized when $\psi=f_Z$.
\end{proof}
This yields a sufficient condition for the existence of vanishing OMAs in Bergman-type spaces:
\begin{corollary}
\label{coro:OMA_vanishing}
    Let $\alpha>-1$, $0\notin Z$ be a finite set in the unit disc, and  $G_Z$ be the solution of the extremal problem in \eqref{eqn:extremal_problem}. If $G_Z$ has a zero $z^*$ in $\D\setminus Z$, then the $c$-OMA associated to $B_Z$ vanishes at $z^*$ for $c$ large enough.
\end{corollary}
The problem of whether the extremal function $G_Z$ can pick up extra zeros in $\D$ has been the object of study in many classical works on Bergman-type spaces during the past decades. For the case in which $Z$ is a single point, it is shown in \cite{HedenmalmZhu1992} that there exists an $r\in (0, 1)$ such that $G_{\{r\}}$ has a zero $z^*\ne r$ in the unit disc if and only if $\alpha>4$. On the other hand, thanks to the zero-divisor property, $G_Z$ cannot have any extraneous zeros for any $-1<\alpha\le1$. Shimorin conjectured in \cite{Shimorin01} that for all $\alpha>1$ there exists an extremal function $G_Z$ having extra zeros. Hedenmalm and Perdomo proposed in \cite{HedenmalmPerdomo2004} the choice of $Z$ as a ``smeared two-rays'' configuration of points approaching $1$. With the help of numerical methods, they indicated for all $\alpha > 1.04$ the existence of an extra zero for $G_Z$ for some $Z$. Very recently, \cite{LXY26} gave a proof of the existence of an extremal function $G_Z$ with extra zeros for all $\alpha> 1$. This, together with Corollary \ref{coro:OMA_vanishing}, implies that OMAs can have a zero inside the unit disc, provided that $\alpha>1$.
\begin{remark}
\label{rem:equiv_oma_zero}
The same orthogonality argument as in Lemma \ref{lemma:Blaschke_OMA} shows that the conclusion of Theorem \ref{theo:zeros}(i) is not
invariant under passage to equivalent Hilbert space
norms, even if the monomials remain orthogonal and
the reproducing kernel remains normalized at the origin.
Indeed, one can produce vanishing OMAs in a renorming of
$\mathcal H_\gamma$ for any $\gamma\ge0$ by changing
just the coefficient of $(z\overline w)^2$ in its
reproducing kernel.

To see this, fix $r\in(0,1)$ and, for $M>0$, let
$\widetilde{\mathcal H}_\gamma$ be the space with
reproducing kernel
\[
\widetilde k(z,w)=k(z,w)+M(z\overline w)^2.
\]
Clearly, $\widetilde{\mathcal H}_\gamma$ coincides with
$\mathcal H_\gamma$ with equivalence of norms.
The orthogonal projection of $1$ onto the subspace
of functions in $\widetilde{\mathcal H}_\gamma$
vanishing at $r$ is given by
\[
P_M(z):=1-\frac{\widetilde k(z,r)}
                   {\widetilde k(r,r)}
=1-\frac{k(z,r)+Mr^2z^2}{k(r,r)+Mr^4}.
\]
As $M\to\infty$, we have
\[
P_M(z)\longrightarrow 1-\frac{z^2}{r^2}
\]
locally uniformly in $\D$. Hence, by Hurwitz's theorem,
$P_M$ has an extra zero in $\D\setminus\{r\}$ for
all sufficiently large $M$.

Let $b_r(z) = \frac{r-z}{1-r z}$.
Since $P_M/b_r$ is holomorphic in a neighborhood of
$\overline{\D}$, it belongs to
$\Mult(\widetilde{\mathcal H}_\gamma)$.
The same orthogonality argument as in
Lemma \ref{lemma:Blaschke_OMA} and
Corollary \ref{coro:OMA_vanishing} shows that
$P_M/b_r$ is the $c$-OMA associated to $b_r$ in
$\widetilde{\mathcal H}_\gamma$ for all sufficiently
large $c$. In particular, this OMA vanishes in $\D$.
\end{remark}

Note that the function of Lemma \ref{lemma:Blaschke_OMA} is the OMA associated to a vanishing function. We will give an alternative argument proving Theorem \ref{theo:zeros} (ii), which does not rely on the solution of Shimorin's conjecture and provides OMAs associated to invertible polynomials of degree one that are single Blaschke factors, in the case $\alpha>1$.
As mentioned in the introduction, this argument was found by ChatGPT. It relies on positivity properties
of the conjugate-linear functional
  \[
    L_r(h):=\int_\D\frac{b_r(z)\overline{h(z)}}{(1-r\overline z)^2}|1+tz|^2dA_\alpha(z)\qquad 0<r\le1
    \]
    where $b_r(z)=\frac{r-z}{1-rz}$.
\begin{lemma}
    \label{lemma:Herglotz}
    For all $\alpha>1$ and $0<t<1$, there exists an $r_0<1$ such that
    \begin{equation}
    \label{eqn:positivereal}
    \Re L_r(zh)\ge0
    \end{equation}
    for all $r_0<r<1$ and for all $h \in H^\infty$ satisfying $\Re h \ge 0$ and $h(0)\in\mathbb R$.
\end{lemma}
\begin{proof}
  Integration in polar coordinates or the classical Forelli--Rudin estimates (see \cite[Proposition 1.4.10]{Rudin08}) show that
\begin{equation}
\label{eqn:dct}
\int_\D\frac{|1+tz|^2}{|1-z|^2(1-|z|^2)}\,dA_\alpha(z) < \infty
\end{equation}
since $\alpha > 1$.
Hence an application of the dominated convergence theorem shows that
\[
\varepsilon_r:=\int_\D\frac{1}{1-|z|^2}\left|\frac{b_r(z)}{(1-r\overline z)^2}-\frac{1}{(1-\overline z)^2}\right||1+tz|^2\,dA_\alpha(z)\underset{r\to1}{\to} 0. 
\]
Let $h \in H^\infty$ with $\Re h \ge 0$ and $h(0) \in \mathbb{R}$. By Carathéodory's inequality,
\[
|h(z)|\le\frac{1+|z|}{1-|z|}h(0), 
\]
which implies
\[
|L_r(zh)-L_1(zh)|\le\varepsilon_r\sup_{z\in\D}(1-|z|^2)|zh(z)|\le 4\varepsilon_r h(0).
\]
On the other hand, orthogonality yields 
\[
L_1(zh)=\int_\D\frac{\overline{zh(z)}}{(1-\overline z)^2}|1+tz|^2\,dA_\alpha(z)=\frac{t}{\alpha+2}h(0) \ge 0,
\]
since
\[
\int_\D|z|^2\,dA_\alpha(z)=\frac{1}{\alpha+2}
\]
and, after expanding $|1+tz|^2=1+tz+t\overline z+t^2|z|^2$, the only term that contributes to $L_1(zh)$ is $tz$. The reverse triangle inequality implies
\[
\Re L_r(zh)\ge\left(\frac{t}{\alpha+2}-4\varepsilon_r\right)h(0),
\]
which is non-negative provided that $r$ is close enough to $1$.
\end{proof}

\begin{proof}[Proof of Theorem \ref{theo:zeros}(ii)]

  Fix $\alpha>1$ and $0<t<1$, and set $f(z)=1+tz$. Define $s_r:=L_r(1-z^2)$. Then $s_r \in \mathbb{R}$ by the conjugation symmetry of the integrand. The dominated convergence theorem (cf.\ \eqref{eqn:dct}) implies
\begin{equation}
\label{eqn:s_r}
\lim_{r\to 1}s_r=s_1= \int_\D \frac{1 + \overline{z}}{1 - \overline{z}} |1 + t z|^2 \, d A_\alpha(z) = 
\int_\D\frac{1-|z|^2}{|1-z|^2}|1+tz|^2\,dA_\alpha(z) > 0,
\end{equation}
where the last equality again follows by conjugation symmetry.
Thanks to this and to Lemma \ref{lemma:Herglotz}, there exists an $r$ sufficiently close to $1$ such that $s_r>0$ and \eqref{eqn:positivereal} holds. Define
\[
c=c_r=\frac{1}{s_r},
\]
and pick any $\psi$ in the unit ball of $H^\infty$. Thanks to Lemma \ref{lem:basic_variational}, we are left to show that
\begin{equation}
    \label{eqn:variational_2}
    \Re\langle1-cb_rf, (b_r-\psi)f\rangle_{A^2_\alpha}\ge 0
\end{equation}
To this end, set $g=b_r-\psi$ and define
\[
h(z):=\frac{g(0)(1-z^2)-(1-rz)^2g(z)}{z},
\]
which belongs to $H^\infty$.
Without loss of generality, all Taylor coefficients of $\psi$ can be assumed to be real; if not, replace $\psi$ with $\frac{1}{2}(\psi+\overline{\psi(\overline{\cdot})})$, which does not change the left-hand side of \eqref{eqn:variational_2}. Hence $h$ is analytic, $h(0)$ is real, and for almost all $\xi\in\mathbb T$, a computation shows that
\[
\Re h(\xi)=|1-r\xi|^2(1-\Re(\overline{b_r(\xi)}\psi(\xi)))\ge0.
\]
It follows that $\Re h \ge 0$ on $\mathbb{D}$, so Lemma \ref{lemma:Herglotz} applies to $h$, and hence
\[
\begin{split}
&\frac{1}{c^2}\Re\langle1-cb_rf, c g f\rangle_{A^2_\alpha}\\
=& s_rg(0)-\Re\int_\D b_r(z)\overline{g(z)}|1+tz|^2\,dA_\alpha(z)\\
=&s_rg(0)-\Re L_r\left(g(0)(1-z^2)-zh\right)\\
=&\Re L_r(zh)\ge0.
\end{split}
\]
    This proves \eqref{eqn:variational_2} and concludes the proof.
\end{proof}
\begin{remark}
    \eqref{eqn:s_r} shows that $c_r$ stays bounded as $r \to 1$, so the vanishing
    OMAs occur for bounded $c$.
   If $0<t<1$, then for large $c$,  the $c$-OMA associated to $f(z)=1+tz$ is $1/f$ as the latter belongs to $H^\infty$, and therefore it does not vanish.
\end{remark}

\bibliographystyle{amsplain}
\bibliography{references}
\end{document}